\documentclass[11pt,reqno]{amsart}
\usepackage[T1]{fontenc}
\usepackage[utf8]{inputenc}
\usepackage{lmodern,amsmath,amssymb,mathtools,booktabs}
\usepackage[a4paper,margin=27mm]{geometry}
\usepackage{microtype,xcolor}
\usepackage[colorlinks=true,linkcolor=blue!50!black,citecolor=blue!50!black,urlcolor=blue!50!black]{hyperref}
\hypersetup{pdftitle={},pdfauthor={},pdfsubject={},pdfkeywords={},pdfcreator={}}
\pdftrailerid{}
\numberwithin{equation}{section}
\newtheorem{theorem}{Theorem}[section]
\newtheorem{proposition}[theorem]{Proposition}
\newtheorem{lemma}[theorem]{Lemma}
\newtheorem{corollary}[theorem]{Corollary}
\theoremstyle{definition}
\newtheorem{remark}[theorem]{Remark}
\newtheorem{example}[theorem]{Example}
\newcommand{\F}{\mathbb F}
\newcommand{\R}{\mathbb R}
\newcommand{\C}{\mathbb C}
\newcommand{\OO}{\mathcal O}
\newcommand{\UU}{\mathcal U}
\newcommand{\id}{\operatorname{id}}
\newcommand{\tr}{\operatorname{tr}}
\newcommand{\GL}{\operatorname{GL}}

\newcommand{\Disc}{\operatorname{Disc}}

\newcommand{\TT}{\mathsf T}
\newcommand{\NN}{\mathsf N}
\newcommand{\CC}{\mathcal C_3}

\title[Orbit closures of unital three-dimensional algebras]
{Orbit closures of three-dimensional unital algebras}
\author{Alejandro Jes\'us Bermejo Vald\'es}
\address{Riojan Health Service, Piqueras 98, 26006 Logro\~no, La Rioja, Spain}
\email{ajbermejo@riojasalud.es}
\date{November 9, 2026}

\begin{document}
\begin{abstract}
We give necessary and sufficient criteria for degeneration between real
or complex three-dimensional unital algebras, with the unit fixed.
The canonical trace complement reduces the problem to a trace-free
binary multiplication and three decorating tensors. A separable
section cubic gives an orbit closure with at most six orbits.
For singular cubics, a triangular reduction controls arbitrary,
possibly unbounded changes of basis and yields explicit target lists.
An orbit closure contains infinitely many orbits precisely when its
kernel is zero, its trace covector is nonzero, and its symmetric
scalar form is not a multiple of the square of that covector.
Every finite orbit closure has at most nine real or seven complex
orbits, and both bounds are sharp. For every complex closure with
infinitely many orbits, we give defining prime ideals, explicit
normalizations, conductor ideals and a criterion for normality. These closures have
exactly four isomorphism types as varieties. Two closures can
have identical proper boundaries while only one is normal.
Every allowed degeneration is realized by an explicit change of basis.
Real closures are Euclidean;
complex closures also agree with Zariski closure. We further describe
the singular limits of the real region with three complex quadratic
subalgebras when the isomorphism class is allowed to vary.
\end{abstract}
\maketitle

\section{Introduction}

A three-dimensional unital algebra need not be associative or commutative.
Its quadratic elements nevertheless provide a small geometric object:
a binary cubic on the quotient by the unit. When this cubic is separable,
its three roots over an algebraic closure specify three quadratic
subalgebras. Their multiplication and the alternating part of the
ambient product give coordinates for the isomorphism problem.
The question considered here is which of these data can survive in a
degeneration.

Let \(\F=\R\) or \(\C\), fix \(W=\F1\oplus\F^2\), and let \(\UU\)
be the affine space of bilinear products on \(W\) with the fixed
two-sided unit \(1\). The group
\[
G=\{g\in\GL(W):g1=1\}
\]
acts by \(m^g(x,y)=g^{-1}m(gx,gy)\). We write \(\OO(B)=G\cdot B\)
and use Euclidean closure unless another topology is specified.
The source of a degeneration is a fixed algebra.
The \emph{proper boundary} of an orbit means
\(\partial\OO(B)=\overline{\OO(B)}\setminus\OO(B)\), rather than
the topological boundary in the ambient space \(\UU\).

We determine the orbit closure of every law in \(\UU\).
We first treat sources whose section cubic is separable. For such a source,
the boundary contains at most three double-root
orbits, one triple-root orbit, and one zero-cubic orbit. The double-root
orbits retain one pair of scalar and trace parameters. At a triple root
or at the zero cubic, all scalar and alternating decorations vanish.
This last assertion requires control of arbitrary changes of basis:
checking a collection of weighted contractions establishes sufficiency
but does not exclude additional limits.

For singular sources, a distinguished root line reduces arbitrary
changes of basis to triangular matrices. The resulting formulas give
all limits within and between the double-root, triple-root, and
zero-cubic strata (Theorem \ref{thm:singularDT}, Proposition
\ref{prop:Nzerorho}, and Theorem \ref{thm:Nnonzerorho}).
Unbounded matrices can preserve scalar and alternating data that
vanish for separable sources. The zero-kernel stratum also contains
orbit closures with a continuous family of nonisomorphic targets.
Corollary \ref{cor:finiteness} characterizes exactly when this occurs
and gives sharp bounds of nine real and seven complex orbits in
the finite case.

For the closures with infinitely many orbits, Section
\ref{sec:geometry} goes beyond the list of degeneration targets.
It gives defining prime ideals, normalization morphisms and reduced
singular loci over \(\C\). Normality is determined by the vanishing
of the scalar commutator and of the relative invariant
\(\rho\operatorname{adj}(S)\rho^{\mathsf t}\).
Corollary \ref{cor:sameboundary} exhibits two closures with the
same proper boundary and different normality behavior.
The quadric and rank-one determinantal models are classical
\cite{BV}; so are the Perazzo cubic threefold underlying one of
the nonnormal models and its projection from the Segre variety
\cite[Example 1 and Theorem 4.2]{GR}. Their identification with these
orbit closures is the assertion at issue. We compute the conductor
ideals and all fibres of both nontrivial normalizations, including
a fibre of length three at the origin of one model.

The canonical trace complement and its four complex commutative kernels
are given by Eraliyeva and Kaygorodov \cite[Lemmas 1, 3--4]{EK}.
Their classification concerns unital commutative algebras, up to
isomorphism. The cubic and its normalized idempotents also belong
to the invariant theory of binary multiplications
\cite[arXiv version, Theorem 4.5]{RS}. We recall the needed reductions and prove the
orbit-closure assertions for the full, possibly noncommutative product.

The closest degeneration results are those of Kaygorodov and Volkov
\cite{KV} for two-dimensional algebras. In the notation introduced below,
the vector part of a split separable source is their \(E_1(\Gamma)\),
with
\[
\Gamma=(-1-r_2,r_1-1,r_2-1,-r_1-1).
\]
Its double-root limits have their parameters
\(D_2(r_i-1,-r_i-1)\). The vector contraction to \(A_3\), and the
subsequent contraction to zero, are also present in their degeneration
diagram. Thus neither these vector limits nor the contraction mechanism
is new. The issue here is the complete lift to a unital product,
including the scalar bilinear form and the scalar commutator.
The triangular analysis also handles the scalar form together with
both parts of the commutator for every singular source. Ordinary
congruence of symmetric forms and the kernel stabilizers are used
as standard reductions, not as new classification results.
The proof is independent of the completeness of the classification
in \cite{KV}; this matters because \cite{EK} records an omission in
that classification.

The two associative targets are themselves classical: they are
\(A_{04}\) and \(A_{01}\) in \cite[Theorem 11 and Remark 13]{EK}.
The assertion here is that they are the only possible triple-root and
zero-cubic limits of every fixed separable source, even when the
source is noncommutative.

The associative subproblem is already known. Ivanova and Pallikaros
\cite[Section 6]{IP} determine the complete complex degeneration
picture for three-dimensional associative algebras; their introduction
also recalls Gabriel's earlier results for unital associative algebras.
The criteria below impose no associativity identity.

The question of finiteness of the orbit decomposition has a broader
history. Arzhantsev and Timashev study finiteness for every affine
embedding of a fixed homogeneous space \cite{AT}; their Example 2,
following Popov \cite{Popov74}, treats \(\mathrm{SL}_2\).
Popov also classifies connected affine groups for which every
orbit closure in every algebraic action has finitely many orbits
\cite[Theorem 1]{Popov20}. Those universal questions differ from
the criterion for a specified law in the present \(\GL_2\)
representation. Our claims concern the explicit degeneration
criteria, sharp bounds and tensor descriptions for this representation.

The one-parameter family studied in \cite{Bermejo} provides an example.
For every fixed nonzero parameter, we obtain its complete unital
orbit closure. We then compare fixed-orbit limits with limits of the
region having three complex quadratic subalgebras.

\section{The canonical complement and the section cubic}

For \(x\in B\), let \(L_x\) and \(R_x\) denote left and right
multiplication. Put
\[
\tau_B(x)=\frac{\tr L_x+\tr R_x}{6},\qquad V_B=\ker\tau_B.
\]
Since \(\tau_B(1)=1\), this gives \(B=\F1\oplus V_B\).
On \(V_B\), the product has a unique expression
\begin{equation}\label{eq:decomposition}
xy=(\varphi(x,y)+\omega(x,y))1+\mu(x,y)
       +\rho(x)y-\rho(y)x,
\end{equation}
where \(\varphi\) and \(\mu\) are symmetric, \(\omega\) is alternating,
\(\mu\) takes values in \(V_B\), and
\[
\tr L_x^\mu=0,\qquad \rho(x)=\tr L_x.
\]
Indeed, the symmetric vector product has trace zero by the definition
of \(\tau_B\). Every alternating map
\(\Lambda^2V_B\to V_B\) is uniquely of the form
\((x,y)\mapsto\rho(x)y-\rho(y)x\); taking its left trace identifies
\(\rho\).

In a basis \(u,v\) of \(V_B\), write
\[
\mu(u,u)=Au+Bv,\quad
\mu(u,v)=Cu-Av,\quad
\mu(v,v)=Du-Cv.
\]
The \emph{section cubic} is
\begin{equation}\label{eq:cubic}
q_B(x,y)=\det(xu+yv,\mu(xu+yv,xu+yv))
       =Bx^3-3Ax^2y-3Cxy^2-Dy^3.
\end{equation}
The determinant is taken in the basis \(u,v\).
A projective direction \([z]\) is a zero of \(q_B\) precisely when
\(\F1+\F z\) is a subalgebra. This subalgebra is associative and
commutative, since its multiplication is determined by a quadratic
equation for \(z\).

A change of basis \(g\in\GL(V_B)\) gives
\begin{align}
\mu^g(x,y)&=g^{-1}\mu(gx,gy),&
q_{\mu^g}(x)&=\det(g)^{-1}q_\mu(gx),\label{eq:qcov}\\
\varphi^g&=g^*\varphi,&
\omega^g&=g^*\omega,&
\rho^g&=\rho\circ g.\label{eq:decorcov}
\end{align}
Consequently
\begin{equation}\label{eq:disccov}
\Disc(q_{\mu^g})=\det(g)^2\Disc(q_\mu).
\end{equation}
The term \emph{separable} means that this discriminant is nonzero.

The singular cubics give the following kernels:
\begin{equation}\label{eq:kernels}
\begin{array}{c|ccc|c}
 &\mu(u,u)&\mu(u,v)&\mu(v,v)&q(x,y)\\ \hline
D&u&-v&0&-3x^2y\\
T&v&0&0&x^3\\
N&0&0&0&0 .
\end{array}
\end{equation}
These normal forms hold over both \(\R\) and \(\C\). They follow
either by reducing the binary cubic in \eqref{eq:cubic}, or directly
from its root multiplicities. Over \(\R\), a separable cubic has
one or three real projective roots.

For a separable kernel, every root direction has a unique nonzero
idempotent. Over \(\C\), denote these idempotents by \(e_1,e_2,e_3\).
They satisfy
\begin{equation}\label{eq:frame}
e_1+e_2+e_3=0,\qquad
\mu(e_i,e_i)=e_i,\qquad
\mu(e_i,e_j)=-e_i-e_j\quad(i\ne j).
\end{equation}
To see the last identity, use \(e_i,e_j\) as a basis and impose
trace zero on both multiplication operators. The third idempotent
is then \(-e_i-e_j\).
We use
\[
h_i=\varphi(e_i,e_i),\qquad r_i=\rho(e_i),\qquad
\kappa=\omega(e_1,e_2),\qquad r_1+r_2+r_3=0.
\]
When all three roots are defined over \(\F\), the full table in
\(1,e_1,e_2\), with \(\beta=(h_3-h_1-h_2)/2\), is
\begin{equation}\label{eq:generic}
\begin{aligned}
e_1^2&=h_1 1+e_1,& e_2^2&=h_2 1+e_2,\\
e_1e_2&=(\beta+\kappa)1-(1+r_2)e_1+(r_1-1)e_2,\\
e_2e_1&=(\beta-\kappa)1+(r_2-1)e_1-(r_1+1)e_2.
\end{aligned}
\end{equation}
Permuting the three idempotents permutes the pairs \((h_i,r_i)\);
an odd permutation reverses the sign of \(\kappa\).
In particular, the stabilizer of any separable law is finite.
For a real algebra, only real idempotents will index real double-root
limits.

\section{A boundedness lemma}

The following estimate is the reason that scalar decorations cannot
persist at the two most singular kernels.

\begin{lemma}\label{lem:bounded}
Let \(\mu\) be a commutative product on a nonzero finite-dimensional real or
complex normed vector space \(V\). Assume
\[
\mu(x,x)=0\ \Longrightarrow\ x=0.
\]
There is a constant \(c>0\), depending on \(\mu\) and the norm, such
that for every \(g\in\GL(V)\),
\[
\|g\|\le c^{-1}\sup_{\|x\|=1}\|\mu^g(x,x)\|.
\]
Thus a convergent sequence \(\mu^{g_n}\) has bounded \(g_n\).
Every convergent subsequence \(g_n\to g_0\), with
\(\mu^{g_n}\to\nu\), satisfies
\begin{equation}\label{eq:hom}
g_0\nu(x,y)=\mu(g_0x,g_0y).
\end{equation}
\end{lemma}

\begin{proof}
The continuous function \(\|\mu(x,x)\|\) has a positive minimum \(c\)
on the unit sphere. Hence
\(\|\mu(x,x)\|\ge c\|x\|^2\). Choose a unit vector \(x\) with
\(\|gx\|=\|g\|\). Since
\(\mu(gx,gx)=g\mu^g(x,x)\), we obtain
\[
c\|g\|^2\le\|g\|\|\mu^g(x,x)\|.
\]
Division by \(\|g\|>0\) proves the estimate. Passing to the limit in
\(g_n\mu^{g_n}(x,y)=\mu(g_nx,g_ny)\) gives \eqref{eq:hom}.
\end{proof}

\begin{lemma}\label{lem:separable}
A two-dimensional trace-free commutative product with separable
section cubic has no nonzero square-zero element.
\end{lemma}

\begin{proof}
If \(\mu(u,u)=0\) for a nonzero \(u\), complete \(u\) to a basis.
Then \(A=B=0\) in \eqref{eq:cubic}, and
\(q(x,y)=-y^2(3Cx+Dy)\), which is not separable.
The same argument applies after complexification.
\end{proof}

We shall also use the covariant trace form
\begin{equation}\label{eq:H}
H_\mu(x,y)=\tr(L_x^\mu L_y^\mu),\qquad
H_{\mu^g}=g^*H_\mu.
\end{equation}
For the double-root kernel,
\[
H_D(u,u)=2,\qquad H_D(u,v)=H_D(v,v)=0.
\]
For \(T\) and \(N\), the form \(H\) is zero.

A convergence in \(\UU\) can always be put into canonical complements.
Indeed, suppose \(m_n=m_B^{A_n}\to m_C\). On
\(W=\F1\oplus V_C\), define
\[
F_n(1)=1,\qquad F_n(v)=v-\tau_{m_n}(v)1.
\]
For sufficiently large \(n\), \(F_n\) is invertible and \(F_n\to\id\).
Moreover \(F_n(V_C)=\ker\tau_{m_n}\). Thus
\(m_n^{F_n}\to m_C\), while \(A_nF_n\) maps \(V_C\) onto \(V_B\).
After fixing bases of these two complements, the remaining changes
of basis are matrices \(g_n\in\GL_2(\F)\), and all transformation
laws above apply. No boundedness assumption on the original
\(A_n\) is required.

Fixing the unit does not exclude unital targets of unrestricted
changes of basis. If unital laws converge to a unital law, their
units converge: the left and right unit equations form a linear
system whose coefficient matrix has full column rank at the limit.
A change of basis tending to the identity therefore aligns the units.
Nonunital limits are excluded; for example, the unrestricted change
\(t\,\id_W\) takes any product to \(t m\), which tends to zero.

\section{Sources with separable section cubic}

Define \(D(a,\ell)\) by the products
\begin{equation}\label{eq:Dzero}
u^2=a1+u,\qquad uv=(\ell-1)v,\qquad
vu=-(\ell+1)v,\qquad v^2=0.
\end{equation}
The unit is \(1\). Two such algebras are isomorphic exactly when their
pairs \((a,\ell)\) agree. In fact, the kernel has a unique nonzero
idempotent \(u\), and its automorphisms are \(u\mapsto u\),
\(v\mapsto sv\), \(s\ne0\).

Let
\[
\TT_\F=\F[z]/(z^3),\qquad
\NN_\F=\F[x,y]/(x,y)^2.
\]
In the basis \(1,u,v\), the only nonzero product between \(u,v\)
in \(\TT_\F\) is \(u^2=v\); all such products vanish in \(\NN_\F\).

\begin{theorem}\label{thm:main}
Let \(B\) be a three-dimensional unital algebra over \(\F=\R\)
or \(\C\), with separable section cubic. Let
\[
I_\F(B)=\{e\in V_B\setminus\{0\}:\mu(e,e)=e\},\qquad
h(e)=\varphi(e,e),\quad r(e)=\rho(e).
\]
Then
\begin{equation}\label{eq:closure}
\overline{\OO(B)}
=\OO(B)\ \cup\
 \bigcup_{e\in I_\F(B)}\OO(D(h(e),r(e)))
 \ \cup\ \OO(\TT_\F)\ \cup\ \OO(\NN_\F).
\end{equation}
Over \(\C\), the same formula holds for Zariski closure.
There are \(d+3\) orbits in \eqref{eq:closure}, where \(d\) is the
number of distinct pairs \((h(e),r(e))\).
Thus \(1\le d\le3\); if the real cubic has only one real root,
then \(d=1\).
\end{theorem}

\begin{proof}[Necessity]
Use canonical complements as above and suppose \(B^{g_n}\to C\).
By Lemmas \ref{lem:bounded} and \ref{lem:separable}, after taking
a subsequence we have \(g_n\to g_0\).

If \(q_C\) is separable, \eqref{eq:disccov} implies
\(\det(g_0)\ne0\), so \(C=B^{g_0}\).

Suppose \(C\) has double-root kernel \(D\), with basis \(u,v\) as
in \eqref{eq:kernels}. Since \(H_{\mu_C}\ne0\), \eqref{eq:H} excludes
\(g_0=0\). Equation \eqref{eq:disccov} gives \(\det(g_0)=0\);
thus \(g_0\) has rank one. From \(\mu_C(v,v)=0\) and \eqref{eq:hom},
\(\mu_B(g_0v,g_0v)=0\), whence \(g_0v=0\).
Therefore \(e=g_0u\ne0\), and \eqref{eq:hom} gives
\(\mu_B(e,e)=e\). Taking limits in \eqref{eq:decorcov} yields
\[
\varphi_C(u,u)=h(e),\quad
\varphi_C(u,v)=\varphi_C(v,v)=0,\quad
\omega_C=0,\quad
\rho_C(u)=r(e),\quad\rho_C(v)=0.
\]
This is precisely \(D(h(e),r(e))\).

If \(C\) has triple-root kernel \(T\), then \(\mu_C(v,v)=0\) first gives
\(g_0v=0\), and \(\mu_C(u,u)=v\) then gives
\(\mu_B(g_0u,g_0u)=0\), hence \(g_0u=0\).
If \(C\) has zero kernel, the same conclusion follows by applying
\eqref{eq:hom} to every square. In either case \(g_0=0\).
Equations \eqref{eq:decorcov} now force
\(\varphi_C=\omega_C=\rho_C=0\). The resulting laws are
\(\TT_\F\) and \(\NN_\F\), respectively.

These cases exhaust the binary cubics over \(\C\).
They also exhaust the possible real limits: a nonzero singular
real cubic of degree three has either a real triple root or a
real double root and a real simple root.
\end{proof}

\begin{proof}[Sufficiency and explicit bases]
Fix \(e\in I_\F(B)\). The trace-free operator \(L_e^\mu\) has
eigenvalues \(1,-1\). Choose a nonzero \((-1)\)-eigenvector \(f\).
Trace zero for \(L_f^\mu\) gives \(\mu(f,f)=\lambda e\).
In the basis
\begin{equation}\label{eq:doublebasis}
1,\quad e,\quad t f,\qquad t>0,
\end{equation}
the vector products tend to \(D\). The scalar and alternating
coefficients transform by \eqref{eq:decorcov}, leaving exactly
\(h(e)\) and \(r(e)\). Hence the limit is \(D(h(e),r(e))\).

Choose \(w\in V_B\) with \(q_B(w)\ne0\), and put \(z=\mu(w,w)\).
Then \(w,z\) are independent. Trace zero implies
\[
\mu(w,z)=\alpha w,\qquad \mu(z,z)=\beta w-\alpha z
\]
for some \(\alpha,\beta\in\F\).
In the basis
\begin{equation}\label{eq:triplebasis}
1,\quad U_t=t w,\quad V_t=t^2 z,
\end{equation}
the kernel products are
\[
\mu_t(U,U)=V,\quad
\mu_t(U,V)=\alpha t^2U,\quad
\mu_t(V,V)=\beta t^3U-\alpha t^2V.
\]
All scalar coefficients and both values of the trace covector tend
to zero. Thus \eqref{eq:triplebasis} gives \(\TT_\F\).
Finally, \(1,tw,tz\) gives \(\NN_\F\).

The displayed bases are invertible for \(t\ne0\).
Over \(\C\), the group \(G\) is irreducible, and its orbit is open
in its irreducible Zariski closure. A nonempty Zariski-open subset of a complex
irreducible variety is Euclidean dense, so the two closures coincide.
Therefore the Euclidean classification just proved is also the
complex Zariski classification.
\end{proof}

\begin{corollary}\label{cor:criteria}
For any fixed separable source \(B\), a triple-root or zero-cubic
target \(C\) is a degeneration of \(B\) if and only if, on its
canonical complement,
\[
\varphi_C=0,\qquad\omega_C=0,\qquad\rho_C=0.
\]
Equivalently, the target must be \(\TT_\F\) or \(\NN_\F\),
according to its cubic type. Noncommutative targets of these two
types never occur in a fixed separable orbit closure.
\end{corollary}

\begin{remark}\label{rem:essential}
The restriction on the source cannot be omitted. Consider the law
\[
u^2=u,\quad uv=1-v,\quad vu=-1-v,\quad v^2=0.
\]
Its section cubic has a double root. In the basis
\(1,U_t=tu,V_t=t^{-1}v\), the products are
\[
U_t^2=tU_t,\quad U_tV_t=1-tV_t,\quad
V_tU_t=-1-tV_t,\quad V_t^2=0.
\]
The limit has zero kernel and nonzero scalar commutator.
Here the changes of basis are unbounded, and the source kernel
has the square-zero element \(v\).
\end{remark}

For comparison, every double-root law has a canonical table
\begin{equation}\label{eq:Dfull}
\begin{aligned}
u^2&=a1+u,&v^2&=c1,\\
uv&=(b+k)1+pu+(\ell-1)v,&
vu&=(b-k)1-pu-(\ell+1)v.
\end{aligned}
\end{equation}
It is a limit of \(B\) precisely when
\(b=c=k=p=0\) and \((a,\ell)=(h(e),r(e))\) for some
\(e\in I_\F(B)\). These conditions include the requirement that the
double-root line be a square-zero two-sided ideal.

Every triple-root law similarly has the table
\begin{equation}\label{eq:Tfull}
u^2=a1+v,\quad v^2=c1,\quad
uv=(b+k)1+pu+\ell v,\quad
vu=(b-k)1-pu-\ell v.
\end{equation}
Its fixed-orbit criterion is \(a=b=c=k=p=\ell=0\).
These six vanishings are intrinsic: they say exactly that the three
tensors in Corollary \ref{cor:criteria} vanish.

\subsection{Orbit incidence and dimensions}

\begin{proposition}\label{prop:incidence}
Let \(B\) and \(d\) be as in Theorem \ref{thm:main}.
For every \(a,\ell\in\F\),
\[
\begin{aligned}
\overline{\OO(D(a,\ell))}
 &=\OO(D(a,\ell))\cup\OO(\TT_\F)\cup\OO(\NN_\F),\\
\overline{\OO(\TT_\F)}
 &=\OO(\TT_\F)\cup\OO(\NN_\F),\\
\overline{\OO(\NN_\F)}&=\OO(\NN_\F).
\end{aligned}
\]
The orbit dimensions, over the ground field, are respectively
\(6,5,4,2\) for \(B,D(a,\ell),\TT_\F,\NN_\F\).
Over \(\C\), the proper boundary \(\partial\OO(B)\) has \(d\)
irreducible components of dimension \(5\). Any two distinct
components intersect in \(\overline{\OO(\TT_\C)}\).
\end{proposition}

\begin{proof}
The bases
\[
1,\ t(u+v),\ t^2(u-2v)
\quad\hbox{and}\quad
1,\ tu,\ tv
\]
give \(D(a,\ell)\to\TT_\F\) and \(\TT_\F\to\NN_\F\).
To exclude further limits of \(D(a,\ell)\), embed it in a separable
orbit closure using \eqref{eq:generic}, with \(h_1=a,r_1=\ell\).
Theorem \ref{thm:main} restricts any further limit to types \(D,T,N\).
Indeed, the discriminant remains zero on a limit of the double-root
orbit, so the separable orbit in that closure cannot occur.
In a convergence between double-root kernels, the unique nonzero
idempotent varies continuously. Indeed the derivative of
\(x\mapsto\mu(x,x)-x\) at \(u\) is
\(2L_u^\mu-\id=\operatorname{diag}(1,-3)\).
Its scalar square and left trace therefore remain \(a,\ell\).
No different double-root orbit can occur.

For \(\TT_\F\) and \(\NN_\F\), all three decorating tensors
remain zero in canonical complements. The identity
\(\mu(\mu(x,y),z)=0\) for the former is closed and restricts its
limits to kernels \(T,N\); the zero kernel of the latter remains
zero. This proves the closure formulas.

The stabilizer of \(B\) is finite. The stabilizers of the other
three laws have dimensions \(1,2,4\): they are respectively
\(u\mapsto u,\ v\mapsto sv\);
\(u\mapsto su+tv,\ v\mapsto s^2v\);
and \(\GL(V)\).
Since \(\dim G=6\), the stated orbit dimensions follow.
Over \(\C\), the closure of each orbit is irreducible. The finite
union in \eqref{eq:closure} and the closure formulas just proved
give the assertions about boundary components and their intersections.
\end{proof}

Thus the proper incidence diagram, with repeated pairs identified, is
\[
\OO(B)\ \longrightarrow\
\bigl\{\OO(D(h_i,r_i)):1\le i\le d\bigr\}
\ \longrightarrow\ \OO(\TT_\F)\ \longrightarrow\ \OO(\NN_\F).
\]
Each of the \(d\) middle orbits receives an arrow from \(\OO(B)\)
and has an arrow to \(\OO(\TT_\F)\). The indexing lists distinct
pairs and, over \(\R\), only pairs attached to real idempotents.

\subsection{The real Zariski distinction}

Write \(\OO_\R(B)\) and \(\OO_\C(B_\C)\) for the real orbit and
the complex orbit of the complexification. Zariski density of
\(G(\R)\) in \(G(\C)\), applied to the orbit map, gives
\[
\overline{\OO_\R(B)}^{\mathrm{Zar},\R}
=\overline{\OO_\C(B_\C)}^{\mathrm{Zar},\C}\cap\UU(\R).
\]
One can check this equality on vanishing ideals: a real polynomial
vanishing on the real orbit pulls back to a regular function vanishing
on \(G(\R)\), and hence on \(G(\C)\).
For a split real source, the classification of targets with singular
cubic is therefore unchanged if real Euclidean closure is replaced
by real Zariski closure. Theorem \ref{thm:main} over \(\C\) gives exactly
the same singular-cubic candidates. Each real form of such a candidate
has the displayed real normal form, and every candidate already has
a real contraction.

This agreement does not extend to the whole real orbit closure.
For example, the laws of \(\R^3\) and \(\R\times\C\) become
isomorphic over \(\C\), so the latter lies in the real Zariski
closure of the former's real orbit. It is not a real Euclidean
limit: the signs of the nonzero section discriminants differ.

For a nonsplit source, the distinction can occur even at the boundary.
Consider the commutative law
\[
u^2=1+v,\qquad uv=0,\qquad v^2=1+u.
\]
Its real kernel idempotent is \(u+v\), with \(h=2\), whereas its
two nonreal kernel idempotents have \(h=-1\). Hence its real
Euclidean double-root boundary is \(D(2,0)\), but its real Zariski
closure also contains the real law \(D(-1,0)\).
This is why Theorem \ref{thm:main} specifies the topology.

\section{Collision formulas and an example}

For a split source, let \((i,j,k)\) be cyclically ordered and use
\[
E=e_i,\qquad F=t(e_j-e_k).
\]
Then the full transported products are
\begin{equation}\label{eq:pairformulas}
\begin{aligned}
E^2&=h_i1+E,\\
F^2&=t^2(2h_j+2h_k-h_i)1-3t^2E,\\
EF&=t(h_k-h_j+2\kappa)1+t(r_k-r_j)E+(r_i-1)F,\\
FE&=t(h_k-h_j-2\kappa)1-t(r_k-r_j)E-(r_i+1)F.
\end{aligned}
\end{equation}
The section cubic is \(-3y(x^2-t^2y^2)\).
Thus the two roots approaching \(x=0\) collide while the section
generated by \(E\) survives.

A direct triple collision is obtained from
\[
U=t(e_1-e_2),\qquad V=3t^2(e_1+e_2).
\]
The change of basis in \(1,e_1,e_2\) is
\begin{equation}\label{eq:triplematrix}
P_t=
\begin{pmatrix}
1&0&0\\
0&t&3t^2\\
0&-t&3t^2
\end{pmatrix},
\qquad \det P_t=6t^3.
\end{equation}
Writing \(H=2h_1+2h_2-h_3\), its products are
\begin{equation}\label{eq:tripleformulas}
\begin{aligned}
U^2&=t^2H1+V,\\
UV&=3t^3(h_1-h_2+2\kappa)1
       +3t^2(1-r_1-r_2)U+t(r_1-r_2)V,\\
VU&=3t^3(h_1-h_2-2\kappa)1
       +3t^2(1+r_1+r_2)U-t(r_1-r_2)V,\\
V^2&=9t^4h_3 1-3t^2V.
\end{aligned}
\end{equation}
The cubic and its discriminant are
\[
q_t=x(x^2-9t^2y^2),\qquad \Disc(q_t)=2916t^6.
\]
All three roots coalesce, and the full table tends to \(\TT_\F\).

\begin{example}\label{ex:At}
Let \(\mathcal A_s\) have basis \(1,i,j\) and products
\[
i^2=j^2=-1,\qquad ij=0,\qquad ji=s(i+j).
\]
For \(s\ne0\), its kernel idempotents and decorations are
\[
\begin{aligned}
e_1&=\tfrac12 1-\tfrac3s i,&
e_2&=\tfrac12 1-\tfrac3s j,&
e_3&=-1+\tfrac3s(i+j),\\
(h_1,h_2,h_3)&=
\left(-\tfrac14-\tfrac9{s^2},-\tfrac14-\tfrac9{s^2},
                     2-\tfrac{18}{s^2}\right),\\
(r_1,r_2,r_3)&=(\tfrac32,-\tfrac32,0),&
\kappa&=-\tfrac32.
\end{aligned}
\]
Its three double-root boundary orbits are
\[
D\left(-\tfrac14-\tfrac9{s^2},\tfrac32\right),\quad
D\left(-\tfrac14-\tfrac9{s^2},-\tfrac32\right),\quad
D\left(2-\tfrac{18}{s^2},0\right).
\]
Together with \(\TT_\R,\NN_\R\), these are all proper unital
degenerations of the fixed algebra \(\mathcal A_s\).

For \(\mathcal A_1\), a triple-root contraction in the original
basis \(1,i,j\) is
\[
\begin{pmatrix}
1&0&3t^2\\
0&-3t&-9t^2\\
0&3t&-9t^2
\end{pmatrix},
\qquad\det=54t^3.
\]
The matrix \(\operatorname{diag}(1,t,t)\) gives \(\NN_\R\).
Although the varying family \(\mathcal A_s\) tends to
\(\mathcal A_0\) as \(s\to0\), no fixed \(\mathcal A_s\), \(s\ne0\),
degenerates to \(\mathcal A_0\). Its zero kernel has nonzero
scalar form, contrary to Corollary \ref{cor:criteria}.
\end{example}

\section{Sources with singular section cubic}\label{sec:singular}

The boundedness lemma does not apply to a singular source. We instead
follow a distinguished root line and reduce an arbitrary convergent
sequence to triangular matrices. This gives criteria for all the
remaining sources, including limits within a singular stratum.

\subsection{Notation and statement of the criteria}

For \(J=D,T,N\), let \(X_J(a,b,c,k,l,m)\) denote the law with kernel
\(J\) from \eqref{eq:kernels} and decorations
\[
S=\begin{pmatrix}a&b\\b&c\end{pmatrix},\qquad
\omega(u,v)=k,\qquad \rho=(l,m).
\]
Thus \(m=-p\) and \(l=\ell\) in \eqref{eq:Dfull} and
\eqref{eq:Tfull}. The alternating vector contribution to \(uv\)
is \(-mu+lv\); the full commutator is
\[
[u,v]=uv-vu=2k1-2mu+2lv.
\]
Write
\[
T[A,K,L]=X_T(A,0,0,K,L,0),\qquad
Z=X_N(0,0,0,0,0,0).
\]
All sets in the tables below are sets of representatives: their
whole \(G\)-orbits are to be included, and repetitions are harmless.
The notation \(c\F^2\) means \(\{cz^2:z\in\F\}\), whereas
\(k\F=\{kz:z\in\F\}\). In particular \(0\F=\{0\}\).

For a source \(B=X_J(a,b,c,k,l,m)\), define the sets
\(\mathcal Q_D(B)\), \(\mathcal Q_T(B)\), and \(\mathcal R(B)\)
by Tables \ref{tab:triplelimits} and \ref{tab:zerolimits}.
The rows in each table are mutually exclusive.

\begin{table}[ht]
\centering
\caption{Triple-kernel targets. All displayed parameters range over \(\F\).}
\label{tab:triplelimits}
\begin{tabular}{lll}
\toprule
Source condition & \(\mathcal Q_D(B)\) & \(\mathcal Q_T(B)\)\\
\midrule
\(m\ne0\) &
\(\{T[cz^2,0,mz]:z\in\F\}\) & same\\
\(m=0,\ c\ne0\) &
\(\{T[cz^2,0,0]:z\in\F\}\) & same\\
\(m=c=0,\ b\ne0\) &
\(\{T[A,0,0]:A\in\F\}\) & same\\
\(m=c=b=0\) &
\(\{T[0,K,0]:K\in k\F\}\) & \(\{T[0,0,0]\}\)\\
\bottomrule
\end{tabular}
\end{table}

\begin{table}[ht]
\centering
\caption{The set \(\mathcal R(B)\) of zero-kernel targets.}
\label{tab:zerolimits}
\begin{tabular}{ll}
\toprule
Source condition & Representatives in \(\mathcal R(B)\)\\
\midrule
\(m\ne0\) & \(X_N(0,0,c,0,0,m),\ Z\)\\
\(m=0,\ c\ne0\) & \(X_N(0,0,c,0,0,0),\ Z\)\\
\(m=c=0,\ b\ne0\) &
\(X_N(A,B,0,(k/b)B,0,0),\quad A,B\in\F\)\\
\(m=c=b=0\) &
\(X_N(0,0,0,K,0,0),\quad K\in k\F\)\\
\bottomrule
\end{tabular}
\end{table}

\begin{theorem}\label{thm:singularDT}
Let \(B=X_J(a,b,c,k,l,m)\), where \(J=D\) or \(T\).
The following lists give its entire orbit closure.
\begin{enumerate}
\item If \(J=D\), the list consists of \(B\),
\(X_D(a,0,0,0,l,0)\), all representatives in
\(\mathcal Q_D(B)\), and all representatives in \(\mathcal R(B)\).
\item If \(J=T\), the list consists of \(B\), all representatives
in \(\mathcal Q_T(B)\), and all representatives in \(\mathcal R(B)\),
with one replacement: when \(m=c=b=k=0\), the zero-kernel list is
\[
\{X_N(a,0,0,0,l,0),Z\}.
\]
\end{enumerate}
Consequently a given law is a degeneration of \(B\) if and only if
it is isomorphic to a law in the corresponding list.
The closures are real Euclidean closures over \(\R\), and both
Euclidean and Zariski closures over \(\C\).
\end{theorem}

The last replacement is essential. The basis
\(1,u,t^{-1}v\) takes \(X_T(a,0,0,0,l,0)\) to
\(X_N(a,0,0,0,l,0)\); the scalar square and the trace need not vanish.
Likewise, a double-root source with \(m=c=b=0\) and \(k\ne0\)
can have a noncommutative triple-root limit.

For clarity, membership in the zero-kernel lists can also be tested
without finding an isomorphism. Let the proposed zero-kernel target
have decorations \(S',k',\rho'\). The four rows of
Table \ref{tab:zerolimits} are equivalent, respectively, to
\begin{enumerate}
\item \(k'=0\) and \(S'=(c/m^2)(\rho')^{\mathsf t}\rho'\);
\item \(k'=0,\ \rho'=0,\ \operatorname{rank}S'\le1\), with the
nonzero sign of \(S'\), over \(\R\), equal to the sign of \(c\);
\item \(\rho'=0\), and either
\[
k\ne0:\quad \det S'=-\frac{b^2}{k^2}(k')^2,
\]
or \(k=0,\ k'=0\), with \(\det S'\le0\) over \(\R\) and no
further restriction on \(S'\) over \(\C\);
\item \(S'=0,\ \rho'=0,\ k'\in k\F\).
\end{enumerate}
In the exceptional \(T\)-case, if \(l\ne0\) the criterion is
\(k'=0,\ S'=(a/l^2)(\rho')^{\mathsf t}\rho'\).
If \(l=0\), it is \(k'=0,\rho'=0\), and \(S'\) has rank at most one
and belongs to the congruence closure of \(\operatorname{diag}(a,0)\).
This last condition is a rank condition over \(\C\), and also a sign
condition over \(\R\).

\subsection{Triangular reduction and necessity}

For
\[
g=\begin{pmatrix}s&0\\r&d\end{pmatrix},\qquad sd\ne0,
\]
the six transformed decorations are
\begin{equation}\label{eq:triangledec}
\begin{aligned}
a'&=as^2+2bsr+cr^2,& b'&=d(bs+cr),&c'&=cd^2,\\
k'&=ksd,&l'&=ls+mr,&m'&=md.
\end{aligned}
\end{equation}
The kernels transform as follows:
\begin{equation}\label{eq:trianglekernels}
\begin{array}{c|ccc}
&\mu^g(u,u)&\mu^g(u,v)&\mu^g(v,v)\\ \hline
D&su-3sr\,d^{-1}v&-sv&0\\
T&s^2d^{-1}v&0&0\\
N&0&0&0.
\end{array}
\end{equation}

\begin{lemma}\label{lem:triangular}
After passing to a subsequence and making changes of basis tending
to the identity on the target, the following reductions are valid.
\begin{enumerate}
\item A degeneration from \(D\) to \(T\) has
\[
g_n=\begin{pmatrix}s_n&0\\r_n&-3s_nr_n\end{pmatrix},
\qquad s_n\longrightarrow0.
\]
\item A degeneration from \(D\) to \(N\) has triangular matrices
as above with \(s_n\to0\) and \(s_nr_n/d_n\to0\).
\item A degeneration from \(T\) to \(N\) has triangular matrices
with \(s_n^2/d_n\to0\).
\item A degeneration within the \(D\)-stratum reduces to its
kernel stabilizer \(\operatorname{diag}(1,d_n)\).
A degeneration within the \(T\)-stratum reduces to
\[
\begin{pmatrix}s_n&0\\r_n&s_n^2\end{pmatrix}.
\]
\end{enumerate}
In the zero-kernel cases a fixed target basis may first be chosen.
No boundedness of \(g_n\), \(r_n\), or \(d_n\) is assumed.
\end{lemma}

\begin{proof}
The source has a distinguished line \(\F v\): the double root for
\(D\), and the unique root for \(T\).
The inverse images of this line under the changes of basis have
a convergent subsequence in \(\mathbb P^1(\F)\).
Choose \(v\) on their limit and align the lines by matrices tending
to the identity. The resulting matrices are triangular.
For \(D\), the trace form is \(2s_n^2u^*\otimes u^*\), where
\(u^*\) is dual to \(u\); a target of type \(T\)
or \(N\) therefore forces \(s_n\to0\).
Formula \eqref{eq:trianglekernels} gives the other conditions.
For a \(T\)-target the coefficient
\(z_n=-3s_nr_n/d_n\) tends to \(1\). Right multiplication by
\(\operatorname{diag}(1,z_n)\), which tends to the identity, makes
this coefficient exactly \(1\).

Within the \(D\)-stratum, the nonzero kernel idempotent near \(u\)
and its \((-1)\)-eigenline give a basis tending to \(u,v\), in which
the kernel is exactly \(D\). The implicit-function argument used
in Proposition \ref{prop:incidence} supplies the idempotent.
Within the \(T\)-stratum, if \(\nu_n\to T\), the basis
\(u,\nu_n(u,u)\) tends to \(u,v\) and puts the kernel exactly into
form \(T\). The identity
\(\nu_n(\nu_n(x,y),z)=0\) verifies the remaining products.
The matrices left after these corrections belong to the displayed
stabilizers.
\end{proof}

\begin{proof}[Proof of Theorem \ref{thm:singularDT}: necessity]
The discriminant vanishes on every limit of a singular source.
For a \(T\)-source the polynomial identity
\(\mu(\mu(x,y),z)=0\) also excludes a \(D\)-target.

Within the \(D\)-stratum, the decorations have weights
\[
(a,b,c,k,l,m)\longmapsto(a,db,d^2c,dk,l,dm).
\]
If the weighted coordinates are nonzero, convergence bounds \(d\).
A nonzero limiting \(d\) gives the same orbit; \(d\to0\) gives
\(X_D(a,0,0,0,l,0)\). If all weighted coordinates vanish, there is
only the original orbit in this stratum.

For \(D\to T\), substitute \(d=-3sr\) in
\eqref{eq:triangledec}, with \(s\to0\).
If \(m\ne0\), convergence of \(l'=ls+mr\) bounds \(r\);
the only surviving entries are \(a'=cr_0^2\) and \(l'=mr_0\).
If \(m=0,c\ne0\), boundedness of
\(as^2+2bsr+cr^2\) again bounds \(r\).
If \(m=c=0,b\ne0\), it bounds \(sr\), leaving an arbitrary \(a'\).
If \(m=c=b=0\), only \(k'=-3ks^2r\) can survive.
These are the four rows of \(\mathcal Q_D(B)\).

Within the \(T\)-stratum put \(d=s^2\).
Unless all decorations vanish, the coordinates
\(c'=cs^4,\ m'=ms^2,\ k'=ks^3\), followed when necessary by
\(b'=bs^3,\ a'=as^2,\ l'=ls\), bound \(s\).
If \(s\) tends to a nonzero number, either \(r\) is bounded or
all the coordinates depending on \(r\) vanish identically; the
limit is in the source orbit. If \(s\to0\), the same first three
cases as above give \(\mathcal Q_T(B)\). In the fourth case all
decorations tend to zero. The undecorated \(T\)-law is unchanged
by its kernel stabilizer.

It remains to consider zero kernels. For a \(D\)-source we already
have \(s\to0\). For a \(T\)-source with \(m\ne0\), boundedness of
\(m'=md\) bounds \(d\), and \(s^2/d\to0\) forces \(s\to0\).
Then boundedness of \(l'=ls+mr\) bounds \(r\).
For \(m=0,c\ne0\), boundedness of \(c'=cd^2\) gives the same
conclusion, and boundedness of \(a'\) bounds \(r\).
In both cases the limiting scalar form is
\(c(r_0,d_0)^{\mathsf t}(r_0,d_0)\); the limiting covector is
\(m(r_0,d_0)\), and the alternating scalar form vanishes.
This proves the first two rows of \(\mathcal R(B)\).

If \(m=c=0,b\ne0\), convergence bounds \(sd\).
For a \(T\)-source, the identity
\[
s^3=(s^2/d)(sd)
\]
forces \(s\to0\); this is already known for \(D\).
Convergence of \(a'\) then bounds \(sr\).
Writing \(A=2b\lim sr\) and \(B=b\lim sd\) gives the third row.
When \(m=c=b=0,k\ne0\), the same argument with \(k'=ksd\)
forces \(s\to0\), and only \(k'\) can survive.
Finally, if \(m=c=b=k=0\), a \(D\)-source has zero decorations in
the limit. For a \(T\)-source, the only possibly nonzero coordinates
are \(as^2,ls\). Unless \(a=l=0\), they bound \(s\).
A nonzero limit of \(s\) gives a law isomorphic to
\(X_N(a,0,0,0,l,0)\); a zero limit gives \(Z\).
This proves all exclusions.
\end{proof}

\subsection{Explicit changes of basis}

All the matrices in this subsection act on \(V\); add the unit as
the first basis vector. The parameter \(t\) tends to zero through
positive real values. The formulas also apply over \(\C\).

For the extra \(D\)-target use \(g=\operatorname{diag}(1,t)\).
For the first two rows of Table \ref{tab:triplelimits}, take
\(s=t,\ r=z\) if \(z\ne0\), and \(r=t\) if \(z=0\).
Use \(d=-3sr\) for a \(D\)-source and \(d=s^2\) for a \(T\)-source.
For the third row take \(s=t,\ r=A/(2bt)\) when \(A\ne0\);
for \(A=0\) take \(r=t\).
In the last \(D\)-row, a nonzero \(K\) is obtained with
\[
s=t,\qquad r=-\frac{K}{3kt^2},\qquad d=\frac{K}{kt}.
\]
For \(K=0\), take \(s=r=t,\ d=-3t^2\).
In the last \(T\)-row use \(\operatorname{diag}(t,t^2)\).
Substitution in \eqref{eq:triangledec} proves the asserted limits.

For the first two rows of Table \ref{tab:zerolimits}, use
\(\operatorname{diag}(t,1)\) for the nonzero representative and
\(\operatorname{diag}(t,t)\) for \(Z\).
For the third row the target with parameters \(A,B\) is obtained by
\begin{equation}\label{eq:Npaths}
\begin{cases}
\displaystyle
\begin{pmatrix}t&0\\ A/(2bt)&B/(bt)\end{pmatrix},
 & B\ne0,\\[6pt]
\displaystyle
\begin{pmatrix}t^2&0\\ A/(2bt^2)&t^{-1}\end{pmatrix},
 & B=0,\ A\ne0,\\[6pt]
\operatorname{diag}(t,t), & A=B=0.
\end{cases}
\end{equation}
The middle path is needed: setting \(B=0\) in the first matrix
would make it singular. These matrices work for both \(D\) and
\(T\), and also for a zero-kernel source whenever that row applies.
In the fourth row use
\(\operatorname{diag}(t,K/(kt))\) when \(K\ne0\), and
\(\operatorname{diag}(t,t)\) otherwise.
The exceptional \(T\)-target uses \(\operatorname{diag}(1,t^{-1})\).
Every displayed matrix is invertible for \(t\ne0\) under its stated
conditions. This completes sufficiency in
Theorem \ref{thm:singularDT}.

\subsection{Sources with zero cubic}

For a real symmetric matrix \(S\), let \(i_+(S),i_-(S)\) denote
its positive and negative indices. Write \(S'\preceq S\) when
these two indices do not increase. Over \(\C\), write
\(S'\preceq S\) when \(\operatorname{rank}S'\le\operatorname{rank}S\).

\begin{proposition}\label{prop:Nzerorho}
Let \(B=X_N(a,b,c,k,0,0)\), with symmetric scalar matrix \(S\).
A law \(C\) belongs to its orbit closure if and only if its kernel
and covector vanish and its remaining decorations \(S',k'\) satisfy
\[
S'\preceq S,\qquad
\begin{cases}
k'=0,& k=0,\\
\det S'=(\det S)(k'/k)^2,& k\ne0.
\end{cases}
\]
Over \(\R\), the rank inequality is included in the two index
inequalities.
\end{proposition}

\begin{proof}
The kernel and covector remain zero. Congruence preserves rank and
real inertia, which can only decrease in a limit. The formula
\(\det(g^{\mathsf t}Sg)=\det(g)^2\det S\), together with
\(k'=k\det g\), gives the stated equation.

For sufficiency, diagonalize the symmetric forms by congruence.
If \(k\ne0\), \(k'\ne0\), and \(S,S'\) have the same rank, the
rank, inertia, and determinant conditions give a congruence with
determinant \(k'/k\). Its sign, when necessary, can be changed by
a reflection preserving \(S\).
The only rank drop with \(k'\ne0\) is from rank one to zero;
in a basis with \(S=\operatorname{diag}(a,0)\), it is realized by
\(\operatorname{diag}(t,(k'/k)t^{-1})\).
If \(S=0\), a constant matrix with the prescribed determinant suffices.
When \(k'\) is zero, a nonzero rank-one target is obtained from
a vector on which \(S\) has the required nonzero value, followed
by the contraction \(\operatorname{diag}(1,t)\).
The zero target uses \(\operatorname{diag}(t,t)\).
For \(k=0\) the same rank-drop contractions, together with constant
congruences when ranks agree, prove the ordinary congruence-closure
criterion.
\end{proof}

\begin{theorem}\label{thm:Nnonzerorho}
Let \(B\) have zero kernel and nonzero covector. Choose its canonical
basis so that
\[
B=X_N(a,b,c,k,1,0).
\]
Define
\[
\mathcal A(B)=
\begin{cases}
a-b^2/c+c\F^2,&c\ne0,\\
\F,&c=0,\ b\ne0,\\
\{a\},&c=b=0.
\end{cases}
\]
Its orbit closure is the union of the source orbit, the orbits
of \(X_N(A,0,0,0,1,0)\) for \(A\in\mathcal A(B)\), and the
orbits represented by \(\mathcal R(B)\) in
Table \ref{tab:zerolimits}. The last set consists precisely of
the targets whose covector is zero.
\end{theorem}

\begin{proof}
If the limiting covector is nonzero, normalize it to \((1,0)\).
Changes tending to the identity make every covector in the sequence
equal to \((1,0)\). The remaining matrices have the form
\[
g=\begin{pmatrix}1&0\\x&y\end{pmatrix},\qquad y\ne0.
\]
When \(c\ne0\), put \(z=x+b/c\) and \(d_0=a-b^2/c\). The scalar
coordinates become
\[
a'=d_0+cz^2,\qquad b'=cyz,\qquad c'=cy^2,\qquad k'=ky.
\]
Convergence bounds \(z\) and \(y\). A nonzero limiting \(y\)
gives the source orbit; \(y\to0\) gives \(A=d_0+cz_0^2\).
When \(c=0,b\ne0\), the formulas
\(a'=a+2bx,\ b'=by,\ k'=ky\) give all \(A\in\F\).
When \(c=b=0\), the coordinate \(a'=a\) is fixed and only
\(k'=ky\) varies. This proves the nonzero-covector list.
For its sufficiency use \(y=t\) and, respectively,
\[
x=z-b/c,\qquad x=(A-a)/(2b),\qquad x=0.
\]

If the covector tends to zero, align its kernel after taking a
subsequence. The matrices are triangular as in
\eqref{eq:triangledec}, with \(s\to0\), but there is no additional
kernel constraint. For \(c\ne0\), convergence bounds \(r,d\),
leaving the rank-one form \(c(r_0,d_0)^{\mathsf t}(r_0,d_0)\).
For \(c=0,b\ne0\), it bounds \(sr,sd\), giving the third row of
Table \ref{tab:zerolimits}. For \(c=b=0\), only \(ksd\) can survive.
The matrices given above for \(\mathcal R(B)\) realize every
representative. Thus they also prove sufficiency here.
\end{proof}

These statements are effective normal-form criteria, not a
requirement to search for an unspecified limiting sequence.
To test the possible source orbit in Theorems
\ref{thm:singularDT} and \ref{thm:Nnonzerorho}, one only needs the
displayed kernel stabilizers. For example, for \(T\) the equations
\eqref{eq:triangledec} with \(d=s^2\) reduce successively to
\(s^2=m'/m\), \(s^4=c'/c\), or \(s^3=b'/b\), using the first
nonzero entry in this order. They determine \(r\) from \(l'\),
\(b'\), or \(a'\), respectively. If all three entries vanish,
use \(s^3=k'/k\), \(s=l'/l\), or \(s^2=a'/a\).
The remaining equations must also hold. The all-zero tuple is
handled separately. Only finitely many scalar roots are tested;
over \(\R\), only real nonzero roots are allowed.
The analogous equations for \(D\) use \(s=1,r=0\);
for a zero kernel with covector \((1,0)\) use \(s=1\).
Proposition \ref{prop:Nzerorho} handles the remaining zero-kernel
case.

For arbitrary original bases, if \(B^{S}\) is the chosen source
normal form, a displayed path tends to \(M\), and \(C^{H}=M\),
then \(S\operatorname{diag}(1,g(t))H^{-1}\) is the required
change of basis from \(B\) to \(C\).
Thus Theorems \ref{thm:main}, \ref{thm:singularDT},
\ref{thm:Nnonzerorho} and Proposition \ref{prop:Nzerorho}
together cover every real or complex three-dimensional unital
source and target. Complex Euclidean and Zariski closures agree
by the orbit argument used in Theorem \ref{thm:main}.

\subsection{An orbit closure with a continuous family of orbits}

\begin{example}\label{ex:infinite}
Consider \(B=X_N(0,0,1,0,1,0)\). Explicitly,
\[
u^2=0,\qquad v^2=1,\qquad uv=v,\qquad vu=-v.
\]
For every \(z\in\F\), the basis \(1,u+zv,tv\) tends to
\[
C_{z^2}=X_N(z^2,0,0,0,1,0).
\]
The algebras \(C_A\) and \(C_{A'}\) are isomorphic only if \(A=A'\):
their intrinsic tensors satisfy \(\varphi=A\rho^{\mathsf t}\rho\),
with \(\rho\ne0\).
Hence this one orbit closure contains infinitely many orbits,
indexed by all \(A\in\C\) over \(\C\), and by \(A\ge0\) over
\(\R\). Its remaining proper targets are the rank-one scalar law
\(X_N(0,0,1,0,0,0)\) and \(Z\).
\end{example}

The finite-orbit conclusion for separable sources therefore has
no extension to arbitrary sources. The distinction is caused by
the nonzero covector in the zero-kernel stratum, rather than by
the cubic alone.

\begin{corollary}\label{cor:finiteness}
The orbit closure of a three-dimensional unital algebra contains
infinitely many orbits if and only if
\[
q_B=0,\qquad \rho_B\ne0,\qquad
\varphi_B\notin\F\,\rho_B^{\mathsf t}\rho_B.
\]
Every finite orbit closure has at most nine orbits over \(\R\)
and at most seven over \(\C\). Both bounds are sharp.
\end{corollary}

\begin{proof}
For a zero-kernel source with nonzero covector, normalize
\(\rho=(1,0)\). The condition on \(\varphi\) is exactly
\((b,c)\ne(0,0)\). In that case \(\mathcal A(B)\) is infinite,
and its parameters distinguish the target orbits as in
Example \ref{ex:infinite}. If \(b=c=0\), Theorem
\ref{thm:Nnonzerorho} gives at most four orbits.
Proposition \ref{prop:Nzerorho} also gives at most four when
\(\rho=0\).

The two tables give at most nine real or seven complex orbits
for a \(D\)-source, and at most eight real or six complex orbits
for a \(T\)-source. To count the only row with two free parameters,
observe that in
\(X_N(A,B,0,(k/b)B,0,0)\) all cases \(B\ne0\) are isomorphic.
For \(B=0\), the nonzero \(A\)'s give two real orbits and one
complex orbit; \(A=0\) gives \(Z\).
Likewise \(T[A,0,0]\) has three real or two complex orbits.
The other rows of either table have at most two orbits.
The separable bound is six.
Finally \(X_D(0,1,0,0,0,0)\) has two distinct double-root orbits,
three real (two complex) triple-root orbits, and four real
(three complex) zero-kernel orbits. These attain the asserted bounds.
\end{proof}

\section{Geometry of the closures with infinitely many orbits}
\label{sec:geometry}

We now work over \(\C\) and give every orbit closure its reduced
structure. The infinite families in Theorem \ref{thm:Nnonzerorho}
also allow an explicit study of their geometry. For a zero-kernel
law with decorations \(S,k,\rho\), put
\[
I(S,\rho)=\rho\,\operatorname{adj}(S)\rho^{\mathsf t}.
\]
Under a change of basis \(g\), both \(I\) and \(\det S\) are
multiplied by \(\det(g)^2\), while \(k\) is multiplied by
\(\det g\). For a source with \(I\ne0\), the numbers
\[
\alpha=\frac{\det S}{I(S,\rho)},\qquad
\beta=\frac{k^2}{I(S,\rho)}
\]
are therefore intrinsic. In the normalization \(\rho=(1,0)\),
the assumption is \(c\ne0\), and
\(\alpha=a-b^2/c\), \(\beta=k^2/c\).

\begin{theorem}\label{thm:geometry}
Let \(B\) be a complex unital law with zero kernel and
\(I(S_B,\rho_B)\ne0\). Choose \(\gamma\in\C\) with
\(\gamma^2=\beta\), and write
\[
\rho=(l,m),\qquad
H=S-\alpha\rho^{\mathsf t}\rho=
\begin{pmatrix}x&y\\y&z\end{pmatrix}.
\]
On the space of laws with fixed canonical complement, the orbit
closure is the affine fourfold \(X_\beta\) with prime ideal
\begin{equation}\label{eq:geometricideals}
\begin{cases}
(k,\ xz-y^2),&\beta=0,\\
(xz-y^2,\ k^2-\beta(zl^2-2ylm+xm^2)),&\beta\ne0.
\end{cases}
\end{equation}
Its geometry is as follows.
\begin{enumerate}
\item If \(\beta=0\), then
\(X_0\simeq\mathbb A^2\times\{xz=y^2\}\) is normal.
Its singular locus is \(H=0\).
\item If \(\beta\ne0\), the normalization is
\begin{equation}\label{eq:normalization}
\begin{aligned}
\nu_\gamma:\mathbb A^4&\longrightarrow X_\beta,\\
(l,m,w_1,w_2)&\longmapsto
(l,m,x=w_1^2,y=w_1w_2,z=w_2^2,
k=\gamma(lw_2-mw_1)).
\end{aligned}
\end{equation}
It is an isomorphism over the source orbit \(k\ne0\).
The reduced singular locus is the entire proper boundary \(k=0\),
which has dimension three. In particular \(X_\beta\) is not normal.
\end{enumerate}
In the full space \(\UU\), the orbit closure is
\(\mathbb A^2\times X_\beta\). Thus the normal closure in (1)
has a four-dimensional singular locus; in (2) the normalization
is \(\mathbb A^6\), and the singular locus has dimension five.
\end{theorem}

\begin{proof}
The polynomial change of coordinates from \(S\) to \(H\) gives
\[
\det H=\det S-\alpha I(S,\rho),\qquad
I(H,\rho)=I(S,\rho).
\]
The orbit lies in the stated zero sets. Conversely, if \(I\ne0\),
normalize \(\rho=(1,0)\). Then \(c\ne0\), and the residual
matrices in Theorem \ref{thm:Nnonzerorho} show that the two ratios
\(\alpha,\beta\) determine the orbit. A choice of the square root
for the residual scaling matches the sign of \(k\) when it is
nonzero. If \(I=0\), the equations give \(k=0\) and \(\det S=0\).
For \(\rho\ne0\), they imply \(S=A\rho^{\mathsf t}\rho\)
for some \(A\in\C\); for \(\rho=0\), they give any symmetric
form of rank at most one. These are precisely the proper targets
in Theorem \ref{thm:Nnonzerorho}, since
\(\alpha+c\C^2=\C\). This proves equality of the underlying sets.

There is also a direct orbit parametrization. With rows
\(\rho=(l,m)\) and \(w=(w_1,w_2)\), the matrix
\(g=\left(\begin{smallmatrix}l&m\\w_1&w_2\end{smallmatrix}\right)\)
transports \(X_N(\alpha,0,1,\gamma,1,0)\) to
\[
S=\alpha\rho^{\mathsf t}\rho+w^{\mathsf t}w,
\qquad k=\gamma\det g,
\qquad \rho=(l,m).
\]
The condition \(\det g\ne0\) defines a dense open subset of
\(\mathbb A^4\). Thus its image has the same closure as the
whole polynomial parametrization. This identifies the closure
independently of the target list.

For \(\beta=0\), the coordinate ring is
\[
R=\C[l,m,w_1^2,w_1w_2,w_2^2]
\simeq\C[l,m,x,y,z]/(xz-y^2).
\]
It is the invariant subring of the polynomial ring
\(\C[l,m,w_1,w_2]\) under \((w_1,w_2)\mapsto(-w_1,-w_2)\).
An element of its fraction field integral over \(R\) belongs
to that polynomial ring and is fixed by the involution, hence
belongs to \(R\). Thus \(R\) is normal. The gradient
\((z,-2y,x)\) gives its singular locus.

Suppose \(\beta\ne0\). Put \(d=lw_2-mw_1\).
The element \(d^2\) belongs to \(R\), but is not a square in
\(\operatorname{Frac}R\): a square root in the larger rational
function field would be \(d\) or \(-d\), neither of which is
fixed by the involution. Hence \(k^2-\beta I\) is irreducible
over \(\operatorname{Frac}R\). Since this polynomial is monic,
\(R[k]/(k^2-\beta I)\) embeds in that field extension and is a
domain. This proves that the displayed ideal is prime.

The map \eqref{eq:normalization} is finite: both \(w_i\) satisfy
monic equations, \(w_1^2=x\) and \(w_2^2=z\).
Over \(k\ne0\), its inverse is
\begin{equation}\label{eq:normalizationinverse}
w_1=\frac{\gamma(ly-mx)}{k},\qquad
w_2=\frac{\gamma(lz-my)}{k}.
\end{equation}
It is therefore birational, and its source is normal, so it is
the normalization.

The equations form a complete intersection of dimension four.
At \(k\ne0\), their Jacobian has rank two: \(H\ne0\), the
first equation has nonzero gradient, and only the second has a
nonzero derivative with respect to \(k\). At \(k=0\), write
\(H=ww^{\mathsf t}\). If \(H\ne0\), the equation \(I=0\)
forces \(\rho\) to be proportional to \(w^{\mathsf t}\).
The two gradients are then dependent. If \(H=0\), the first
gradient is zero. Thus every boundary point is singular.
The preimage of this boundary is the irreducible hypersurface
\(lw_2-mw_1=0\) in \(\mathbb A^4\), so the boundary has
dimension three. Over a boundary point with \(H\ne0\), the
normalization has the two distinct preimages \(w\) and \(-w\).
In particular it is not an isomorphism, and \(X_\beta\) is not normal.

Finally, fix a reference complement \(V\) to the unit.
For every law, the restriction \(\eta=\tau|_V\) gives two affine
coordinates. The shear \(v\mapsto v-\eta(v)1\) identifies
\(V\) with its canonical complement. This construction and its
inverse are polynomial in the structure constants and in \(\eta\).
Consequently the whole space of laws is the product of
\(\mathbb A^2\) with the space of canonical tensors, and each
\(G\)-orbit is the corresponding product of \(\mathbb A^2\)
with a \(\GL_2\)-orbit. Taking closures proves the last assertions.
\end{proof}

\begin{corollary}\label{cor:sameboundary}
The laws
\[
B_0=X_N(0,0,1,0,1,0),\qquad
B_1=X_N(0,0,1,1,1,0)
\]
have identical proper boundaries as reduced subsets of \(\UU(\C)\),
but \(\overline{\OO(B_0)}\) is normal and
\(\overline{\OO(B_1)}\) is not.
Thus the proper degeneration targets do not determine normality
of an orbit closure.
\end{corollary}

\begin{proof}
Both boundaries consist of all \(C_A\) from
Example \ref{ex:infinite}, the rank-one scalar orbit with
\(\rho=0\), and \(Z\). Theorem \ref{thm:geometry} applies with
\(\alpha=0\) and \(\beta=0,1\), respectively.
\end{proof}

The distinction between reduced sets and ideals is essential here.
For example, on the chart \(x\ne0\) and with \(\beta\ne0\),
the equations become
\[
z=y^2/x,\qquad k^2=\frac{\beta}{x}(ly-mx)^2.
\]
Setting \(k=0\) gives a square, so the principal boundary scheme
need not be reduced. Likewise, when \(\beta=0\), the correct
ideal in \eqref{eq:geometricideals} contains \(k\), not merely
\(k^2\). The geometric assertions above concern the reduced
orbit closures and the reduced singular loci.

It remains to treat \(I=0\). Under the infinitude hypothesis of
Corollary \ref{cor:finiteness}, a basis with \(\rho=(1,0)\) then
has \(c=0\) and \(b\ne0\). The change of basis
\[
\begin{pmatrix}1&0\\-a/(2b)&1/b\end{pmatrix}
\]
puts the source into the form
\(E_\lambda=X_N(0,1,0,\lambda,1,0)\), where \(\lambda=k/b\).
This parameter is intrinsic. Indeed, there is a unique covector
\(\eta\) with
\(S=\rho^{\mathsf t}\eta+\eta^{\mathsf t}\rho\), and
\(\omega=\lambda\,\rho\wedge\eta\).

\begin{theorem}\label{thm:isotropicgeometry}
Let \(E_\lambda=X_N(0,1,0,\lambda,1,0)\) over \(\C\).
Write \(S=\left(\begin{smallmatrix}a&b\\b&c\end{smallmatrix}\right)\)
and \(\rho=(l,m)\) for target coordinates.
\begin{enumerate}
\item If \(\lambda\ne0\), put \(j=k/\lambda\).
The canonical-complement orbit closure is defined by the prime
ideal of the \(2\times2\) minors of
\begin{equation}\label{eq:rankonematrix}
M=\begin{pmatrix}
l&m\\ a&b-j\\ b+j&c
\end{pmatrix}.
\end{equation}
It is the normal four-dimensional variety \(Y\) of
\(3\times2\) matrices of rank at most one, and its only singular
point is the origin.
\item If \(\lambda=0\), the canonical-complement orbit closure
\(X\) has prime ideal
\begin{equation}\label{eq:isotropicideal}
(k,\ cl^2-2blm+am^2).
\end{equation}
Its normalization is the finite birational morphism
\[
Y\longrightarrow X,\qquad
(a,b,c,j,l,m)\longmapsto(a,b,c,k=0,l,m),
\]
where \(Y\) is given by \eqref{eq:rankonematrix}.
The reduced singular locus of \(X\) is \(\rho=0\).
The variety \(X\) is not normal.
\end{enumerate}
The full orbit closures in \(\UU\) have the additional
\(\mathbb A^2\) factor. Their singular loci therefore have
dimensions two and five, respectively; in (1) the singular locus
is exactly \(\OO(Z)\).
\end{theorem}

\begin{proof}
The three minors in (1), up to sign, are
\[
am-(b-j)l,\qquad (b+j)m-cl,\qquad ac-b^2+j^2.
\]
For \(\rho\ne0\), normalize \(\rho=(1,0)\).
They give \(c=0\) and \(j=b\). If \(b\ne0\), the resulting
law is in the source orbit; if \(b=0\), it is \(C_a\).
For \(\rho=0\), they give
\(\det S=-(k/\lambda)^2\).
These are exactly the targets in Theorem \ref{thm:Nnonzerorho}.
The six entries of \(M\) are independent linear coordinates.

More directly, a matrix with rows \((l,m)\), \((r,s)\)
transports \(E_\lambda\) to
\[
a=2lr,\quad b=ls+mr,\quad c=2ms,\quad
k=\lambda(ls-mr),\quad \rho=(l,m).
\]
Its invertible locus is dense. For \(\lambda\ne0\), the resulting
matrix \(M\) is
\((1,2r,2s)^{\mathsf t}(l,m)\); these matrices are dense in
\(Y\). For \(\lambda=0\), their images are dense in the
hypersurface in (2). Indeed, on \(l\ne0\) its coordinates
recover \(r=a/(2l)\) and \(s=(b-mr)/l\).

The rank-one parametrization \(M_{ij}=u_i v_j\) identifies the
coordinate ring of \(Y\) with
\[
\C[u_i v_j:1\le i\le3,\ 1\le j\le2]
\subset\C[u_1,u_2,u_3,v_1,v_2].
\]
The minors generate its relations: exchanging crossed factors
reduces monomials with the same row and column degrees to the
same representative. This proves primality. This subring consists
exactly of the polynomials invariant under
\(u_i\mapsto t u_i,\ v_j\mapsto t^{-1}v_j\).
As in the finite-involution argument above, integral closedness
of the polynomial ring implies integral closedness of this
invariant subring. Thus \(Y\) is normal.
A nonzero entry of a rank-one matrix supplies a smooth chart with
four free coordinates. At the origin, all minors have zero
linear part, giving tangent dimension six. This proves (1).

For (2), the criterion in Theorem \ref{thm:Nnonzerorho} gives
exactly \(k=0\) and \(I(S,\rho)=0\). The latter polynomial is
primitive and linear in \(a,b,c\) over \(\C[l,m]\), so it is
irreducible. The ideal \eqref{eq:isotropicideal} is therefore prime.
The morphism from \(Y\) is finite, since
\(j^2=b^2-ac\). On \(l\ne0\) one recovers
\(j=b-am/l\), and on \(m\ne0\) one recovers
\(j=cl/m-b\). It is thus birational, and the normality of \(Y\)
proves that it is the normalization.

The derivatives with respect to \(a,b,c\) are
\(m^2,-2lm,l^2\). All derivatives of \(I\) vanish precisely
when \(l=m=0\), which proves the singular-locus assertion.
At a point with \(\rho=0\) and \(b^2-ac\ne0\), the
normalization has two distinct preimages, distinguished by \(j\).
Hence \(X\) is not normal. The product decomposition from
Theorem \ref{thm:geometry} proves the full-space statements.
\end{proof}

The cubic hypersurface \(X\) in (2) is classical: it is the affine
cone over the Perazzo cubic threefold in \(\mathbb P^4\).
The substitution
\((x_0,x_1,x_2,x_3,x_4)=(c,-2b,a,l,m)\)
turns its equation into
\(x_0x_3^2+x_1x_3x_4+x_2x_4^2=0\); see
\cite[Theorem 4.2(iv)]{GR}, up to rescaling \(x_1\).
The projection from the Segre variety is also classical
\cite[Example 1 and Theorem 4.2(iii)]{GR}. Here its affine-cone
normalization is written in the multiplication coordinates as
the map from \(Y\) that forgets \(j\). The contribution in this
case is the identification of the orbit closure and the intrinsic
conditions selecting it, together with these explicit tensor formulas.

In the case \(\lambda\ne0\), the two equations
\(I=0\) and \(k^2=-\lambda^2\det S\) alone would lose information.
They also hold on the orbit of \(E_{-\lambda}\), although
\(E_{-\lambda}\) and \(E_\lambda\) are not isomorphic.
The first two minors of \eqref{eq:rankonematrix} retain the
unsquared parameter and exclude this extra orbit.

\begin{corollary}\label{cor:normality}
Let \(B\) be a complex three-dimensional unital algebra whose
orbit closure contains infinitely many orbits. That closure is
normal if and only if exactly one of
\[
I(S_B,\rho_B)=0,\qquad \omega_B=0
\]
holds. Its defining prime ideal and normalization are given by
Theorems \ref{thm:geometry} and \ref{thm:isotropicgeometry}.
As abstract varieties, these closures have exactly four
isomorphism types.
\end{corollary}

\begin{proof}
Corollary \ref{cor:finiteness} gives \(q_B=0\),
\(\rho_B\ne0\), and \(S_B\notin\C\rho_B^{\mathsf t}\rho_B\).
In a basis with \(\rho_B=(1,0)\), either \(c\ne0\), or
\(c=0,b\ne0\). These are the two theorems, and
\(\beta=0\) or \(\lambda=0\) is equivalent to \(\omega_B=0\).
The shift by \(\alpha\rho^{\mathsf t}\rho\) and the rescalings
of \(k\) remove all nonzero parameter values from the displayed
models. All four cases occur, at \(B_0,B_1,E_0,E_1\).
The two normal models have singular loci of different dimensions.
The two nonnormal models have different normalizations: one is
smooth, whereas the other has a nonempty singular locus.
They are therefore pairwise nonisomorphic.
\end{proof}

\begin{corollary}\label{cor:CM}
Every complex orbit closure containing infinitely many orbits is
Cohen--Macaulay. The two nonnormal types satisfy Serre's condition
\(S_2\) and fail \(R_1\): their failure of normality occurs in
codimension one.
\end{corollary}

\begin{proof}
The quadric and cubic models are hypersurfaces, and \(X_\beta\)
for \(\beta\ne0\) is a complete intersection. Their coordinate
rings are therefore Cohen--Macaulay. For \(Y\), the ideal of
the maximal minors of the generic \(3\times2\) matrix has
height two. The Hilbert--Burch resolution over the polynomial
ring in its six entries gives depth four, equal to its dimension;
see also \cite[Corollary 2.8]{BV}. Polynomial extension by the two complement
coordinates preserves the Cohen--Macaulay property.
All four rings consequently satisfy \(S_2\). Each nonnormal
model has a singular locus of codimension one, as computed above,
and hence fails \(R_1\). These are consequences of the classical
models, expressed here for the orbit closures.
\end{proof}

\begin{proposition}\label{prop:conductors}
For either nonnormal model, let \(A\subset B\) be its coordinate
ring and its normalization. The conductor
\(\mathfrak c=\{a\in A:aB\subset A\}\) is as follows.
\begin{enumerate}
\item For \(X_\beta\), \(\beta\ne0\), put \(j=k/\gamma\).
Then
\[
\mathfrak c=(j,\ ly-mx,\ lz-my)=\sqrt{(j)}.
\]
Its zero set is the entire reduced proper boundary. The
normalization fibre over a boundary point has two reduced points
if \(H\ne0\), length two supported at one point if
\(H=0,\rho\ne0\), and length three supported at one point
if \(H=0,\rho=0\).
\item For the cubic \(X\) in Theorem \ref{thm:isotropicgeometry}(2),
\[
\mathfrak c=(l,m).
\]
Over \(\rho=0\), the normalization fibre has two reduced points
if \(b^2-ac\ne0\), and length two supported at one point
if \(b^2-ac=0\). Over \(\rho\ne0\) it is a reduced point.
\end{enumerate}
In both cases the conductor is prime. Its zero set is precisely
the locus where the local ring is not normal. The corresponding
statements in \(\UU\) are obtained by the product with
\(\mathbb A^2\).
\end{proposition}

\begin{proof}
In (1), write \(B=\C[l,m,w_1,w_2]\), let \(E\) and \(O\)
be its even and odd parts for \(w\mapsto-w\), and put
\(d=lw_2-mw_1\). Then
\[
B=E\oplus O,\qquad A=E\oplus dE,\qquad
O=Ew_1+Ew_2.
\]
Since \(dO\subset E\), the ideal \(dB\) lies in \(A\)
and hence in its conductor. Conversely, take \(e+df\) in the
conductor, with \(e,f\in E\). Multiplication by each \(w_i\)
shows that \(ew_i\in dE\). The polynomial \(d\) is prime
and divides neither \(w_i\), so \(d\mid e\) in \(B\).
Thus the conductor is exactly
\[
dB=(d,dw_1,dw_2)_A=(j,ly-mx,lz-my)_A.
\]
The quotient \(A/dB\) embeds in the domain \(B/dB\), so this
ideal is prime. Moreover \((dw_i)^2=d^2w_i^2\in(j)\),
which proves \(\mathfrak c=\sqrt{(j)}\).

The fibre over \((H,\rho,j)\) is given by
\(w_iw_h=H_{ih}\) and \(lw_2-mw_1=j\).
When \(H\ne0\), a nonzero square coordinate gives the two
reduced solutions \(w,-w\) on the boundary. When \(H=0\),
the fibre algebra is
\[
\C[w_1,w_2]/\big((w_1,w_2)^2,\ lw_2-mw_1\big).
\]
Its dimension is two or three according as \(\rho\ne0\) or
\(\rho=0\).

In (2), \(B=A[j]=A+Aj\), and the minors give
\[
j^2=b^2-ac,\qquad lj=bl-am,\qquad mj=cl-bm.
\]
Thus \((l,m)B\subset A\). If \(h\in A\) lies in the
conductor, then \(hj\in A\). Reducing modulo \((l,m)B\)
gives this identity in
\[
B/(l,m)B=\C[a,b,c,j]/(j^2-b^2+ac),
\]
which is free with basis \(1,j\) over \(\C[a,b,c]\).
The coefficient of \(j\) must vanish, so \(h\in(l,m)\).
This proves the claimed conductor, which is prime because
\(A/(l,m)=\C[a,b,c]\). The displayed quadratic gives the
stated fibres over \(\rho=0\); over its complement the formulas
for \(j\) give an isomorphism.

For a finite normalization, the conductor is the annihilator of
\(B/A\). Its vanishing set is therefore exactly the set of
points where the normalization fails to be an isomorphism,
equivalently where the local ring is not normal.
\end{proof}

The exceptional fibres also distinguish the two normalization maps;
neither is a double cover of the whole variety, since both are
birational. Their local equations recover familiar singularities.
For \(X_\beta\), after replacing \(k\) by \(j=k/\gamma\),
on \(l\ne0\) use
\[
g=\begin{pmatrix}1/l&-m/l\\0&1\end{pmatrix},\qquad
H'=g^{\mathsf t}Hg,\qquad j'=j/l.
\]
Then \(\rho g=(1,0)\), \(z'=j'^2\), and
\(y'^2=x'j'^2\). The inverse formulas are
\[
x=l^2x',\qquad y=l(mx'+y'),\qquad
z=m^2x'+2my'+j'^2,\qquad j=lj'.
\]
These give an algebraic isomorphism on \(l\ne0\) with the product of
\(\mathbb C^*\times\mathbb A^1\) with the surface
\(u^2=v^2z\). For the cubic \(X\), on \(a\ne0\) set
\[
t=m-(b/a)l,\qquad \delta=(b^2-ac)/a^2.
\]
Its equation becomes \(t^2=\delta l^2\), with \(a,b\)
as the two remaining smooth coordinates, where \(a\ne0\).
The inverse is
\[
m=t+(b/a)l,\qquad c=b^2/a-a\delta.
\]
This too is an algebraic isomorphism of the indicated open subsets.
These are the classical pinch-point equations
\cite[Definition 12]{Kollar}. Along their singular loci, away
from \(x'=0\) or \(\delta=0\), respectively, they are ordinary
double crossings \emph{\'etale locally}, or complex analytically:
one adjoins a square root of the nonzero coefficient to separate
the two branches. A Zariski-local splitting is not asserted.
The charts do not describe the origins of the respective models.

These are complex algebraic statements. The equations alone need
not describe a real Euclidean orbit closure. For instance,
\(X_N(-1,0,0,0,1,0)\) satisfies the complex closure equations
for \(B_0\) in Corollary \ref{cor:sameboundary}, but is excluded
over \(\R\) by \(\mathcal A(B_0)=[0,\infty)\).

\section{Limits of the region with three complex sections}

We now allow the isomorphism class to vary. Let \(\CC\subset\UU(\R)\)
be the set of noncommutative laws whose cubic has three simple
real roots and whose three quadratic subalgebras are isomorphic to
\(\C\). For a root vector \(w\), write
\(\mu(w,w)=\lambda w\). Its section is complex precisely when
\begin{equation}\label{eq:sectiondisc}
\lambda^2+4\varphi(w,w)<0.
\end{equation}
In normalized coordinates this is \(1+4h_i<0\).

\begin{theorem}\label{thm:region}
Let \(C\) be a real unital law with singular section cubic.
The following conditions are necessary and sufficient for
\(C\in\overline{\CC}\).
\begin{enumerate}
\item For a double-root law \eqref{eq:Dfull}:
\(a\le-1/4\) and \(c\le0\).
\item For a triple-root law \eqref{eq:Tfull}: \(c\le0\).
\item For a zero-cubic law: the canonical symmetric scalar form
\(\varphi_C\) is not positive definite; equivalently,
\(\varphi_C(v,v)\le0\) for some nonzero \(v\).
\end{enumerate}
There is no condition on the alternating scalar form or trace
covector in any of these three statements.
\end{theorem}

\begin{proof}[Necessity]
Put a convergent sequence into canonical complements.
For a double-root limit, one real root tends to the simple
idempotent direction \(u\); its normalized idempotent tends to \(u\).
Applying \eqref{eq:sectiondisc} gives \(1+4a\le0\).
The other roots tend to \(v\), whose kernel square is zero, giving
\(c\le0\).

At a triple root, all projective roots tend to \(v\). Choose unit
representatives converging to \(v\), after rescaling the latter.
The corresponding eigenvalues \(\lambda\) tend to zero, so
\eqref{eq:sectiondisc} gives \(\varphi_C(v,v)\le0\).

At the zero kernel, choose a subsequence of one of the real root
directions converging in \(\mathbb P^1(\R)\), with nonzero limit \(v\).
Again \(\lambda\to0\), and the same inequality follows.
The alternating tensors do not enter any square.
\end{proof}

\begin{proof}[Sufficiency]
We give laws converging to each target. They are not required to
belong to a fixed orbit.

For a double-root target, replace its parameters by
\[
a_t=a-t^2,\quad b_t=b,\quad c_t=c-Mt^2,\quad
k_t=k+t,\quad p_t=p,\quad\ell_t=\ell,
\qquad M=2|b|+2,
\]
and replace the vector part of \(v^2\) by \(-3t^4u\).
The kernel is
\[
u^2=u,\quad uv=-v,\quad v^2=-3t^4u.
\]
Its normalized idempotent discriminants are
\[
1+4a-4t^2,\qquad
1+a-t^2+\frac{c}{t^4}-\frac{M\mp2b}{t^2}.
\]
They are negative for all sufficiently small positive \(t\).
The term \(k+t\) ensures noncommutativity for such \(t\).

For a triple-root target, keep \(a,b,p,\ell\), put
\[
c_t=c-Mt,\qquad k_t=k+t,\qquad
M=6|b|+9|a|+10,
\]
and use the trace-free kernel
\begin{equation}\label{eq:smoothing}
\mu_t(u,u)=v,\qquad
\mu_t(u,v)=3t^2u,\qquad
\mu_t(v,v)=-3t^2v.
\end{equation}
Its cubic is \(x(x^2-9t^2y^2)\), with three distinct real roots.
The root vectors \(v,\,3tu+v,\,-3tu+v\) have respective
section discriminants
\[
9t^4+4c_t,\qquad
36t^4+4(9t^2a+6tb+c_t),\qquad
36t^4+4(9t^2a-6tb+c_t).
\]
For \(0<t\le1\) and \(c\le0\), the first expression is at most
\((9-4M)t<0\). Each of the other two is at most
\[
\bigl(36+36|a|+24|b|-4M\bigr)t=-4t<0.
\]

For a zero-cubic target, choose a basis \(u,v\) with
\(c=\varphi_C(v,v)\le0\), and set \(a=\varphi_C(u,u)\),
\(b=\varphi_C(u,v)\). Use the same scalar and alternating
perturbations, but multiply the kernel \eqref{eq:smoothing} by \(t\).
The three directions are unchanged. The first terms in their
discriminants become \(9t^6\) and \(36t^6\), so the same estimates
apply. This family tends to the prescribed zero-cubic law.
\end{proof}

The condition in the triple-root case is independent of the chosen
normal form. The unique root line is \(\R v\), and a kernel
automorphism replaces \(v\) by a positive square multiple.
In the zero-cubic case, the stated condition is invariant under
congruence of \(\varphi\).
For instance, the positive semidefinite rank-one form
\(\operatorname{diag}(1,0)\) is permitted, although it is not
negative semidefinite. The three sections in the approximating
family concentrate near its null line.

Theorem \ref{thm:region} makes the fixed-orbit distinction explicit.
A triple-root law with \(c<0\) can be approached from \(\CC\),
but it cannot belong to the closure of any fixed separable orbit.
The same holds for every zero-cubic law with nonzero decorating
tensors that satisfies the stated scalar condition.

\section{Scope and verification}

The results determine all set-theoretic orbit closures in the
space \(\UU\) of laws with a fixed unit. Section \ref{sec:geometry}
also determines defining prime ideals, normalizations, conductor ideals
and reduced singular loci for every complex closure containing infinitely many
orbits. Those geometric questions remain open here for the other
closures. We do not determine the scheme structures of the
singular loci. Real Zariski closure remains distinct from real
Euclidean closure, as illustrated above.

The supplementary script verifies the displayed changes of basis
as identities in symbolic parameters, the covariance of the
decorating tensors and the kernel trace form, the discriminant
weights, and the constructions in Theorem \ref{thm:region}.
It also implements the triple-root and zero-cubic target tests,
checks all six independent decoration obstructions after changing
the complement, and checks the literal matrices for \(\mathcal A_1\).
The decision functions reject approximate coefficients and free
parameters. A separate script checks the norm estimate by a polynomial
sum-of-squares identity and examines 108 Laurent paths with moving
non-diagonal factors. This finite search is a check, not an
exhaustiveness argument.
For singular sources, a further supplement verifies the universal
triangular formulas, all parameter-dependent contraction families,
the real sign restrictions, the sharp finite-orbit examples, and
finite collections of Laurent paths with moving non-diagonal factors.
It supplies exact normal-form decision functions; unsupported exact
comparisons raise an exception rather than returning a negative answer.
A separate structural check tests transitivity, invariance under
independent changes of source and target bases, orbit dimensions
computed from derivation equations, and preservation of associativity
and commutativity on a finite set of laws.
The geometry checks verify elimination ideals, rational inverses
to the normalization maps, Jacobian calculations, the complete
associative loci in all four kernel types, and compatibility with
opposite algebras. A finite grid compares the geometric equations
with the orbit criteria, including complex parameters and targets
excluded over the reals. A further calculation eliminates the entries
of an invertible change-of-basis matrix directly, using an inverse
to its determinant; it independently recovers all four closure ideals.
It also checks the conductor relations, scheme-theoretic fibre lengths,
the local pinch-point charts and their algebraic inverses.
An independent tensor calculation starts from twelve arbitrary unital
structure constants and reconstructs the canonical decomposition.
It checks the action and commutator conventions, selected singular
contractions and orbit dimensions without importing the other
supplementary modules. All symbolic calculations use SymPy.
These computations supplement the proofs. Exhaustiveness follows
from the boundedness lemma for separable sources and the triangular
reduction for singular sources, not from the finite collection of checks.

\end{document}